\documentclass[10pt,reqno]{amsart}
\usepackage[T1]{fontenc}
\usepackage{lmodern,amsmath,amssymb,amsthm,mathtools}
\usepackage[protrusion=true,expansion=false]{microtype}
\usepackage[hidelinks]{hyperref}
\hypersetup{pdftitle={Geometric Criteria for Dominated Metric Coarsenings with Accumulating Exceptional Sets},pdfsubject={General topology and metric geometry}}
\numberwithin{equation}{section}
\newtheorem{theorem}{Theorem}[section]
\newtheorem{lemma}[theorem]{Lemma}
\newtheorem{proposition}[theorem]{Proposition}
\newtheorem{corollary}[theorem]{Corollary}
\theoremstyle{definition}
\newtheorem{example}[theorem]{Example}
\newtheorem{remark}[theorem]{Remark}
\DeclareMathOperator{\dist}{dist}
\DeclareMathOperator{\cl}{cl}
\newcommand{\td}{\tau_d}
\newcommand{\R}{\mathbb R}

\newcommand{\Q}{\mathbb Q}
\newcommand{\Lip}{\mathcal L}
\newcommand{\Th}{\Theta}

\newcommand{\LSC}{\mathsf L}
\newcommand{\Path}{\mathsf P}
\title[Geometric criteria for dominated metric coarsenings]{Geometric Criteria for Dominated Metric Coarsenings with Accumulating Exceptional Sets}

\author{Ahmad ja'afari kalvan$^{*}$}
\address{Department of Mathematics, Tarbiat Modares University, 14115-134, Tehran, Iran}
\email{ahmad.jaafari@modares.ac.ir}
\thanks{$^{*}$Corresponding author}

\author{Ehsan Shahoseini$^{1}$}
\address{School of Mathematics, Institute for Research in Fundamental Sciences (IPM), P.O. Box: 19395-5746, Tehran, Iran}
\email{shahoseini@ipm.ir}
\thanks{$^{1}$ The second author's research was supported by a grant from IPM.}

\date{}



\begin{document}

\begin{abstract}
Let $d$ be a metric on $X$ and let $\sigma\subseteq\tau_d$ be a prescribed metrizable topology. We ask when a metric $p\le d$ inducing $\sigma$ can agree with $d$ on a neighborhood square at each point outside a given set $F$. Let $S$ be the $\sigma$-closure of the discontinuity set of the identity $(X,\sigma)\to(X,\tau_d)$. If a dominated compatible metric exists, $S$ is precisely the set on which local distortion is unavoidable. When $S$ is locally separable, existence and local agreement are equivalent to $S\subseteq F$ and a nested neighborhood condition measured in $d$ and tested only on $S$. A single positive distance buffer suffices when $S$ is locally compact and zero-dimensional. For compact metrizable targets, alternating lower semicontinuous regularization and shortest-chain closure of $d\wedge 1$ stabilizes at a countable ordinal. The resulting pseudometric is the supremum of the absolute differences of continuous $[0,1]$-valued $d$-nonexpansive functions. Its positivity off the diagonal, together with $S\subseteq F$, characterizes the desired local agreement. An example with $S$ an interval satisfies all single-buffer tests and has a separating first iterate, yet the second iterate collapses the entire interval. A countable restriction shows why zero-dimensionality alone does not suffice.
\end{abstract}
\maketitle

\section{Introduction and main results}\label{sec:intro}
Let $(X,d)$ be a nonempty metric space and $\sigma\subseteq\td$ a metrizable topology on the same set. Given $F\subseteq X$, we seek a metric $p$ such that
\begin{equation}\label{eq:target}
 p\le d,\qquad \tau_p=\sigma,\qquad
 \forall x\notin F\ \exists U\in\sigma:\ x\in U,\quad p|_{U\times U}=d|_{U\times U}.
\end{equation}
Here $p\le d$ is pointwise on $X\times X$, and $U$ is automatically $\td$-open. Exact agreement on a neighborhood square is stronger than equality of the restricted topologies. The problem is not vacuous even when $\sigma$ is metrizable: a prescribed metric $d$ may impose upper bounds on distances incompatible with the desired convergence.

The one-point construction in \cite[Theorem~1.1 and Lemma~2.2]{One} preserves a given metric locally while producing a coarser topology. The finite-point theory in \cite[Theorems~3.4 and~4.1]{Finite} represents prescribed topologies by gauges and a simplicial metric. The additional requirement of domination by a fixed $d$ is addressed in \cite[Section~4]{Infinite}. Its Theorem~4.1 allows arbitrarily many closed discrete centers, and Corollary~4.3 gives the single-buffer test below for finite exceptional sets. Proposition~4.2 of that paper restores $d$ off the target closure of a prescribed exceptional set once a dominated compatible metric is available.

Here we first determine the smallest possible exceptional set from the two ambient neighborhood filters. We then study the existence of the initial dominated metric when that set has accumulation points, is connected, or is uncountable. A second obstruction arises because small $d$-distances can propagate through limits in $\sigma$ and through arbitrarily long chains. The two obstructions require separate tests.

Define
\begin{equation}\label{eq:defect}
 D=\{x\in X:\mathcal N_{\sigma}(x)\ne\mathcal N_{\td}(x)\},
 \qquad S=\overline D^{\,\sigma}.
\end{equation}
Neighborhood filters are ambient, not just relative to $X\setminus F$. Write $\dist_d(A,B)=\inf\{d(a,b):a\in A,b\in B\}$, and use $\inf\varnothing=+\infty$ throughout. A function $f:X\to\R$ is $d$-nonexpansive if $|f(u)-f(v)|\le d(u,v)$ for all $u,v$. A zero-dimensional space here means one with a base of clopen sets. A space is locally separable if each point has a separable open neighborhood. All local separability and local compactness assumptions on $S$ below refer to its $\sigma$-subspace topology.

\paragraph{Geometric neighborhood tests.}
For $x\in W\in\sigma$ consider the following two conditions.
\begin{itemize}
\item[(SB)] Some $V\in\sigma$ satisfies $x\in V\subseteq W$ and $\dist_d(V,X\setminus W)>0$.
\item[(NB)] There are $c\in\Q\cap(0,1]$ and $V_t\in\sigma$ for rational $0<t\le c$ such that
\begin{equation}\label{eq:NB}
\begin{gathered}
 x\in V_t,\qquad V_c\subseteq W,\qquad
 \cl_{\sigma}V_s\subseteq V_t,\\
 \dist_d(V_s,X\setminus V_t)\ge t-s\quad(0<s<t\le c).
\end{gathered}
\end{equation}
\end{itemize}
Condition (NB) controls a whole nested family. Taking two levels shows that it implies (SB). Both tests use $\sigma$-open sets and the given metric $d$.

\begin{theorem}[Geometric restoration criterion]\label{th:main}
Assume $S$ is locally separable. For any $F\subseteq X$, the following are equivalent:
\begin{enumerate}
\item[\textup{(i)}] A metric satisfying \eqref{eq:target} exists.
\item[\textup{(ii)}] $S\subseteq F$ and \textup{(NB)} holds for every $a\in S$ and every $\sigma$-open neighborhood $W$ of $a$.
\item[\textup{(iii)}] $S\subseteq F$ and for every such $(a,W)$ there is a $\sigma$-continuous $d$-nonexpansive function $f:X\to[0,1]$ with $f(a)=0$ and $\inf_{X\setminus W}f>0$.
\end{enumerate}
If these conditions hold, the metric can be chosen to agree locally with $d$ precisely on $X\setminus S$. If $S$ is locally compact and zero-dimensional, \textup{(NB)} in \textup{(ii)} can be replaced by \textup{(SB)}. In particular, no countability, closedness or discreteness of $F$, and no separability of $X$, is required.
\end{theorem}

Section~\ref{sec:chains} gives an open-chain criterion without local separability. On compact metrizable targets a second criterion uses a canonical pseudometric. For a symmetric function $b:X^2\to[0,1]$ vanishing on the diagonal, define
\begin{align}
 (\LSC b)(x,y)&=\sup_{\substack{U\ni x,\ V\ni y\\ U,V\in\sigma}}\ \inf_{u\in U,\ v\in V} b(u,v),\label{eq:L}\\
 (\Path b)(x,y)&=\inf_{x=z_0,\ldots,z_k=y}\sum_{i=1}^{k}b(z_{i-1},z_i),\label{eq:P}
\end{align}
where chains are finite, with $k\ge 1$. The first operation is lower semicontinuous regularization, and the second is shortest-chain closure. Starting at $r_0=d\wedge1$, iterate
\begin{equation}\label{eq:iteration}
 r_{\alpha+1}=\Path\LSC r_\alpha,\qquad
 r_\lambda=\inf_{\alpha<\lambda}r_\alpha\quad(\lambda\text{ a nonzero limit ordinal}).
\end{equation}

\begin{theorem}[Canonical geometric criterion on compact targets]\label{th:canonical}
Suppose $(X,\sigma)$ is compact and metrizable. The iteration \eqref{eq:iteration} stabilizes at a countable ordinal. Its terminal value $r_*$ is the greatest $\sigma\times\sigma$-lower semicontinuous pseudometric bounded by $d\wedge1$, and
\begin{equation}\label{eq:envelope}
\begin{aligned}
 r_*(x,y)=\sup\{&|f(x)-f(y)|: f:X\to[0,1]\\
               &\text{is $\sigma$-continuous and $d$-nonexpansive}\}.
 \end{aligned}
\end{equation}
There exists a metric satisfying \eqref{eq:target} if and only if
\begin{equation}\label{eq:canonicaltest}
 S\subseteq F\qquad\text{and}\qquad r_*(x,y)>0\quad(x\ne y).
\end{equation}
The test uses only $d$, $\sigma$ and $F$. Countable stabilization alone gives no finite algorithm, and $r_*$ itself need not induce $\sigma$ (Remark~\ref{rem:no_max}).
\end{theorem}

Ben Yaacov's results on compact topometric spaces \cite[Theorems~1.6 and~2.5]{BY} give Lipschitz separation and metric recovery when the finer metric is lower semicontinuous in the product of the coarser topology. See also \cite[Theorem~3.5]{Meg} for a functional representation. Our input $d$ need not be lower semicontinuous. We construct a lower semicontinuous pseudometric and apply the compact topometric theorem to its metric quotient. The nested-buffer argument is a Lipschitz version of the Urysohn construction. The issues specific to the present problem are the exact restoration locus, the restriction of the existence test to $S$, and the effect of alternating the two operations in \eqref{eq:iteration}.

Section~\ref{sec:restoration} establishes the restoration mechanism, independently of local separability. Section~\ref{sec:geometry} proves Theorem~\ref{th:main}. Section~\ref{sec:chains} treats the chain and envelope criteria, and Section~\ref{sec:examples} gives examples separating their hypotheses.

\section{Exact local restoration and the defect closure}\label{sec:restoration}
The set $D$ in \eqref{eq:defect} is the discontinuity set of the identity from $(X,\sigma)$ to $(X,\td)$. Its closure $S$ is $\sigma$-closed and hence $d$-closed. On $X\setminus S$ the ambient neighborhood filters coincide, and the two topologies coincide on this common open subspace.

The next formula specializes \cite[Theorem~2.1 and Proposition~4.2]{Infinite}. For nonempty $A$, take the centers to be $a\in A$, with $S_a=X$ and $w_a(x)=q(a,x)$. Then $g_a(x)=q(a,x)$ and the center distance is $q(a,b)$, by the triangle inequality and $q\le d$. The double infimum reduces to \eqref{eq:patch} by the triangle inequality and the choice $b=a$. We give the direct proof for use with the intrinsic set $S$.

\begin{lemma}[A patch with prescribed distances to a closed set]\label{lem:patch}
Let $q\le d$ be metrics on $X$, and let $A\subseteq X$ be $q$-closed. Then
\begin{equation}\label{eq:patch}
 p_A(x,y)=\min\left\{d(x,y),\inf_{a\in A}\big(q(x,a)+q(a,y)\big)\right\}
\end{equation}
is a metric with $q\le p_A\le d$. It satisfies $p_A(a,x)=q(a,x)$ for $a\in A$, and agrees with $d$ on a $d$-open neighborhood square at each $x\notin A$. It is the greatest pseudometric $r\le d$ satisfying $r(a,x)\le q(a,x)$ for $a\in A$, $x\in X$.
\end{lemma}
\begin{proof}
For $A=\varnothing$, take $p_A=d$. Otherwise write $R(x,y)=\inf_{a\in A}(q(x,a)+q(a,y))$. The triangle inequality for $q$ gives $R\ge q$. For all $x,y,z$, we have
\[
 R(x,z)\le d(x,y)+R(y,z),\qquad R(x,z)\le R(x,y)+d(y,z),
\]
by $q\le d$. For $a,b\in A$ we also have
\[
 R(x,z)\le q(x,a)+q(a,y)+q(y,b)+q(b,z).
\]
Taking the two infima yields $R(x,z)\le R(x,y)+R(y,z)$. Together with $d(x,z)\le d(x,y)+d(y,z)$ these bounds cover the four choices in $p_A(x,y)+p_A(y,z)$, proving the triangle inequality. Separation follows from $p_A\ge q$. Choosing $a$ itself in the infimum gives $p_A(a,x)=q(a,x)$.

If $x\notin A$, let $\delta=\dist_q(x,A)>0$. For $y,z\in B_d(x,\delta/4)$, the distances from $y,z$ to $A$ in $q$ exceed $3\delta/4$, whereas $d(y,z)<\delta/2$. Consequently $p_A(y,z)=d(y,z)$. Finally, every competing $r$ satisfies $r(x,y)\le r(x,a)+r(a,y)\le q(x,a)+q(a,y)$ for each $a\in A$ and $r(x,y)\le d(x,y)$. Hence $r\le p_A$.
\end{proof}

\begin{theorem}[Exact restoration locus and unavoidable distortion]\label{th:locus}
Let $D,S$ be as in \eqref{eq:defect}.
\begin{enumerate}
\item For every metric $r$ inducing $\sigma$, every $x\in S$, and every $\sigma$-open neighborhood $U$ of $x$,
\begin{equation}\label{eq:distortion}
 \inf_{\substack{y,z\in U\\y\ne z}}\frac{r(y,z)}{d(y,z)}=0.
\end{equation}
\item If a metric $q\le d$ inducing $\sigma$ exists, the metric $p_S$ of \eqref{eq:patch} induces $\sigma$, has the same distances as $q$ from $S$, and agrees locally with $d$ at precisely the points of $X\setminus S$. Under this existence hypothesis, \eqref{eq:target} is attainable exactly when $S\subseteq F$.
\end{enumerate}
\end{theorem}
\begin{proof}
Take $a\in U\cap D$. Since $\sigma\subseteq\td$, some $d$-ball $B_d(a,\varepsilon)$ contains no $\sigma$-neighborhood of $a$. Choose
\[
 y_n\in\bigl(U\cap B_r(a,1/n)\bigr)\setminus B_d(a,\varepsilon).
\]
Then $0<r(a,y_n)/d(a,y_n)<1/(n\varepsilon)$, proving \eqref{eq:distortion}. The witness $a$ can depend on $U$ and need not equal $x$.

If $S=\varnothing$, then $\sigma=\td$ and $p_S=d$. Otherwise apply Lemma~\ref{lem:patch} with $A=S$. At points of $S$ the $p_S$-balls are exactly the $q$-balls. At any $x\notin S$, the inequalities $q\le p_S\le d$ and equality of the ambient $q$- and $d$-neighborhood filters imply equality of the $p_S$- and $q$-neighborhood filters. Thus $\tau_{p_S}=\sigma$. The ball in Lemma~\ref{lem:patch} lies in $X\setminus S$ and is open in both topologies, because the two agree on that open subspace. This proves local equality outside $S$; \eqref{eq:distortion} rules it out on $S$.
\end{proof}

\begin{corollary}[An omitted accumulation point]\label{cor:missing}
Suppose $F=\{a_n:n\ge1\}$ consists of distinct points with $a_n\to_d z\notin F$, and $D\subseteq F$. Then $S\subseteq F$ if and only if $D$ is finite. If infinitely many $a_n$ are defects, \eqref{eq:distortion} holds at $z$ for every metric inducing $\sigma$. If a dominated compatible metric exists, exact local restoration outside $F$ is possible precisely when $D$ is finite.
\end{corollary}
\begin{proof}
An infinite subset of $F$ contains a subsequence converging to $z$ in $d$ and hence in $\sigma$. Thus infinite $D$ implies $z\in S\setminus F$. Finite $D$ is $\sigma$-closed, so $S=D\subseteq F$. Theorem~\ref{th:locus} gives the remaining assertions.
\end{proof}

\paragraph{Completion of the patch.}
Assume that $q\le d$ induces $\sigma$, that $d$ is complete and that $S\ne\varnothing$. As in \cite[Theorem~2.2(b)]{Infinite}, the completion remainder of $(X,p_S)$ is canonically isometric to that of $(S,q|_{S^2})$. Indeed, let $T$ be the completion of $(X,p_S)$. The isometric inclusion of $S$ extends to an isometry of its completion onto $\overline S^{\,T}$. Since $S$ is $p_S$-closed, $\overline S^{\,T}\cap X=S$.

For a $p_S$-Cauchy sequence $(x_n)$ the numbers
$h_n=\dist_q(x_n,S)=\dist_{p_S}(x_n,S)$ converge to some $h\ge0$ since $|h_n-h_m|\le p_S(x_n,x_m)$. If $h>0$, then eventually $h_n+h_m>h$ and $p_S(x_n,x_m)<h$. Every detour through $S$ costs at least $h_n+h_m$, so \eqref{eq:patch} forces $d(x_n,x_m)=p_S(x_n,x_m)$ on that tail. Completeness of $d$ gives a limit in $X$. If $h=0$, choose $a_n\in S$ with $p_S(x_n,a_n)<h_n+1/n$. The two sequences then have the same limit in $T$. Thus $T\setminus X=\overline S^{\,T}\setminus S$, with the induced distances, and $p_S$ is complete exactly when $q|_{S^2}$ is complete.

\section{Geometric criteria localized to the defect closure}\label{sec:geometry}
Set
\begin{equation}\label{eq:family}
 \Lip(d,\sigma)=\{f:X\to[0,1]: f\text{ is }\sigma\text{-continuous},\ |f(u)-f(v)|\le d(u,v)\ \forall u,v\in X\}.
\end{equation}
For a $d$-nonexpansive function, $\sigma$-continuity need only be tested at $D$: outside $D$ it follows from $d$-continuity. Since $\sigma$ is metrizable, these tests can be expressed using sequences converging to points of $D$.

\begin{lemma}[Nested buffers and scalar cutoffs]\label{lem:cutoff}
For $a\in W\in\sigma$, condition \textup{(NB)} is equivalent to the existence of $f\in\Lip(d,\sigma)$ and $c>0$ such that $f(a)=0$ and $f=c$ on $X\setminus W$, and $0\le f\le c$. It is also equivalent to the point--complement separation in Theorem~\ref{th:main}(iii).
\end{lemma}
\begin{proof}
Assume (NB). Using the rational levels in \eqref{eq:NB}, define
\[
 f(x)=\inf\big(\{t\in\Q\cap(0,c):x\in V_t\}\cup\{c\}\big).
\]
Then $f(a)=0$, and $f=c$ outside $W$. For $0<r\le c$ and $0\le r'<c$, respectively,
\[
 \{f<r\}=\bigcup_{0<t<r}V_t,\qquad
 \{f>r'\}=\bigcup_{r'<t<c}(X\setminus\cl_\sigma V_t),
\]
where the unions are over rational $t$. For the second formula, if $f(x)>r'$, choose $r'<t<t'<f(x)$ and use $\cl_\sigma V_t\subseteq V_{t'}$. Conversely, if $x\notin\cl_\sigma V_t$, then $f(x)\ge t>r'$. These identities give continuity. If $f(x)<f(y)$, choose rational $f(x)<s<t<f(y)$. Then $x\in V_s$, $y\notin V_t$ and $d(x,y)\ge t-s$. Approximating the endpoint levels proves $f(y)-f(x)\le d(x,y)$.

Conversely, if $W\ne X$, take a separating function $g$ as in (iii), choose a rational $0<c\le1$ with $c<\inf_{X\setminus W}g$, and set $f=g\wedge c$. If $W=X$, let $f=0$ and $c=1$. In both cases $V_t=\{f<t\}$ satisfies $V_c\subseteq W$ and $\cl_\sigma V_s\subseteq\{f\le s\}\subseteq V_t$ for $s<t$. For $u\in V_s$ and $v\notin V_t$, $d(u,v)\ge f(v)-f(u)>t-s$, giving the required non-strict bound after taking the infimum. The constant-on-complement form implies (iii) immediately.
\end{proof}

The next lemma turns control at a closed set into exact local equality on its complement.
\begin{lemma}[Patching a pseudometric that controls a core]\label{lem:partialpatch}
Let $A$ be $\sigma$-closed and suppose the ambient $\sigma$- and $d$-neighborhood filters agree outside $A$. Let $q_0\le d$ be a jointly $\sigma$-continuous pseudometric whose balls centered at every $a\in A$ refine the $\sigma$-neighborhoods of $a$. Then a metric $p\le d$ induces $\sigma$ and agrees with $d$ on a common open neighborhood square of each $x\notin A$.
\end{lemma}
\begin{proof}
If $A=\varnothing$, take $p=d$. Otherwise choose a bounded compatible metric $m$ for $\sigma$, and define
\[
 \varphi(x)=\min\{1,\dist_m(x,A)\},\qquad
 H(x)=\inf_{z\in X}(d(x,z)+\varphi(z)).
\]
The infimum is $d$-nonexpansive and $0\le H\le\varphi$. Its zero set is exactly $A$: for $x\notin A$, $\varphi(x)>0$ and $d$-continuity of $\varphi$ gives a positive lower bound near $x$; away from $x$ the $d$-term is bounded below. At $A$, $H$ is $\sigma$-continuous by the upper bound $\varphi$; off $A$, the ambient agreement of topologies gives continuity.

Put
\begin{equation}\label{eq:maxpatch}
 h(x,y)=\min\{d(x,y),H(x)+H(y)\},\qquad p(x,y)=\max\{q_0(x,y),h(x,y)\}.
\end{equation}
For the triangle inequality, $h(x,z)$ is at most $d(x,y)+d(y,z)$ and at most $H(x)+2H(y)+H(z)$. The mixed bounds follow from
\[
 H(x)+H(z)\le
 \min\{d(x,y)+H(y)+H(z), H(x)+H(y)+d(y,z)\}.
\]
These four bounds give $h(x,z)\le h(x,y)+h(y,z)$. This is a version of the metric-collapse construction \cite{Hausdorff,Ishiki,One} with a height function vanishing on $A$. The maximum $p$ is a pseudometric bounded by $d$. For distinct $a,b\in A$, some $q_0$-ball about $a$ misses $b$ by the refinement hypothesis applied to $X\setminus\{b\}$. All other distinct pairs are separated by $h$, so $p$ is a metric.

At $a\in A$, $p(a,y)\le\max\{q_0(a,y),H(y)\}$, which tends to zero as $y\to_\sigma a$, while $p\ge q_0$ gives the reverse local inclusion. At $x\notin A$, $h(x,y)=d(x,y)$ whenever $d(x,y)<H(x)$, and $h(x,y)\ge H(x)$ whenever $d(x,y)\ge H(x)$. Thus $B_p(x,r)=B_d(x,r)$ for $0<r<H(x)$, proving compatibility there. For $y,z\in B_d(x,H(x)/4)$, we have $H(y)+H(z)>3H(x)/2>d(y,z)$, so $p(y,z)=d(y,z)$. This ball is already $p$-open by the ball identity, hence open in both topologies.
\end{proof}

\begin{lemma}[Assembly over a locally separable core]\label{lem:assembly}
Let $A$ be a $\sigma$-closed locally separable subspace. Suppose that for every $a\in A$ and $a\in W\in\sigma$ some $f\in\Lip(d,\sigma)$ satisfies $f(a)=0$ and $\inf_{X\setminus W}f>0$. Then a jointly $\sigma$-continuous pseudometric $q_0\le d$ exists whose balls at every point of $A$ refine all its ambient $\sigma$-neighborhoods.
\end{lemma}
\begin{proof}
For $A=\varnothing$ take $q_0=0$. Otherwise fix a bounded compatible metric $m$ for $\sigma$. By paracompactness of the metrizable space $A$, its cover by separable relatively open neighborhoods admits a locally finite relatively open refinement. Discard empty members. Each member $B$ is separable, being a subspace of a separable metric space. Every member meeting $B$ contains a point of a fixed countable dense subset of $B$. Each of these points belongs to only finitely many members. Thus the intersection graph has countable degree, and every component is countable by taking successive finite graph distances from a vertex. The corresponding unions form a partition $A=\bigsqcup_{i\in I}A_i$ into separable relatively clopen sets. Both $A_i$ and $A\setminus A_i$ are closed in $X$.

If there is only one part, set $G_i=X$. Otherwise take the open expansions
\[
 G_i=\{x: m(x,A_i)<\tfrac13 m(x,A\setminus A_i)\},
\]
where $m(x,E)=\dist_m(x,E)$. Each $G_i$ contains $A_i$ and the $G_i$ are pairwise disjoint by their strict inequalities. This proves local finiteness at points of $A$. For $x\notin A$, choose $0<r<m(x,A)/4$. If $B_m(x,r)$ met $G_i$ and $G_j$ for $i\ne j$, put $u=m(x,A_i)$ and $v=m(x,A_j)$. At a point $w$ in the first intersection,
\[
  u\le m(w,A_i)+m(w,x)<\tfrac13(v+r)+r.
\]
Similarly $v<(u+4r)/3$. Substitution gives $u<2r<m(x,A)$, which is impossible. Thus every point has a neighborhood meeting at most one expansion.

For each $i$, each $n\ge1$, and $a\in A_i$, use the hypothesis and Lemma~\ref{lem:cutoff} with $W=G_i\cap B_m(a,1/n)$. Let $f_{a,n}$ be the cutoff with plateau $c_{a,n}$. Then $b_{a,n}=c_{a,n}-f_{a,n}\in\Lip(d,\sigma)$ with $b_{a,n}(a)=c_{a,n}>0$, $b_{a,n}=0$ outside $W$. The sets $\{b_{a,n}>c_{a,n}/2\}$ cover $A_i$, and the separable metric space $A_i$ is Lindel\"of. Choose a countable subcover for each $n$. Collect all selected functions for a fixed $i$ into a list $(b_{i,j})_{j\ge1}$, repeating if the list is finite. Set
\[
 Q_i(x,y)=\sum_{j\ge1}2^{-j}|b_{i,j}(x)-b_{i,j}(y)|,
 \qquad q_0(x,y)=\sup_{i\in I}Q_i(x,y).
\]
The terms defining $Q_i$ are bounded by $2^{-j}$, so the series converges uniformly on $X^2$. Each $Q_i$ is a jointly $\sigma$-continuous pseudometric, bounded by $1$ and by $d$, and vanishes on $(X\setminus G_i)^2$. Hence the supremum is a pseudometric $\le d$. It is jointly continuous because near each pair $(x,y)$ only finitely many of the $G_i$ meet neighborhoods of either endpoint, so only finitely many $Q_i$ can be nonzero there.

For $s\in A_i$ and a neighborhood $W$ of $s$, choose $n$ such that $B_m(s,2/n)\subseteq W$. Some selected $b=b_{a,n}$ has $b(s)>c_{a,n}/2$ and vanishes outside $B_m(a,1/n)\subseteq W$ (the last inclusion follows from $m(a,s)<1/n$). Its coordinate gives $q_0(s,y)\ge 2^{-j}b(s)>0$ for every $y\notin W$, where $j$ is its index. This proves the claimed neighborhood refinement.
\end{proof}

\begin{proof}[Proof of Theorem~\ref{th:main}, except the single-buffer assertion]
If (i) holds, Theorem~\ref{th:locus} gives $S\subseteq F$, and $f(y)=\min\{1,p(a,y)\}$ separates $a$ from the complement of each of its neighborhoods. Thus (iii) holds, and Lemma~\ref{lem:cutoff} gives (ii). Conversely (ii) implies (iii) by that lemma. If (iii) holds, then by Lemma~\ref{lem:assembly} for $A=S$ the cutoffs produce a pseudometric controlling the ambient neighborhoods on $S$. Lemma~\ref{lem:partialpatch} produces a dominated compatible metric that restores $d$ locally outside $S$. Equation \eqref{eq:distortion} shows that the restoration locus is exact, and $S\subseteq F$ gives \eqref{eq:target}.
\end{proof}

\begin{corollary}[Functional formulation]\label{cor:reflection}
Let $\Th(d,\sigma)$ be the initial topology generated by $\Lip(d,\sigma)$. Under the local separability hypothesis on $S$, \eqref{eq:target} holds if and only if $S\subseteq F$ and $\Th(d,\sigma)=\sigma$. In particular this applies when $S$ is countable, separable, or locally compact metrizable, without assuming $X$ separable.
\end{corollary}
\begin{proof}
If $p$ exists, Theorem~\ref{th:locus} gives $S\subseteq F$, and the functions $y\mapsto\min\{1,p(x,y)\}$ belong to $\Lip(d,\sigma)$ and generate $\sigma$. Conversely, assume $S\subseteq F$ and $\Th(d,\sigma)=\sigma$. For $a\in S\cap W$ with $W\in\sigma$, choose $f_1,\ldots,f_k\in\Lip(d,\sigma)$ and $\varepsilon>0$ such that
\[
 g(y)=\max_{1\le i\le k}|f_i(y)-f_i(a)|,\qquad
 \{y:g(y)<\varepsilon\}\subseteq W.
\]
This follows from the finite-intersection basis for the initial topology (use $g=0$ when $W=X$). A finite maximum preserves continuity and the common Lipschitz bound, so $g$ verifies Theorem~\ref{th:main}(iii). Finally, compact metric neighborhoods are separable, and so are their open subspaces.
\end{proof}

\subsection{Single buffers on locally compact zero-dimensional cores}
The stronger hypothesis on the topology of $S$ in the last assertion of Theorem~\ref{th:main} permits an elementary distance function to replace a nested family. In fact the following holds for any closed core containing $D$.

\begin{theorem}[Single-buffer criterion]\label{th:single}
Let $A\subseteq X$ be $\sigma$-closed, locally compact and zero-dimensional, and suppose $\sigma|_{X\setminus A}=\td|_{X\setminus A}$. Then a metric $p\le d$ inducing $\sigma$ and agreeing locally with $d$ off $A$ exists if and only if \textup{(SB)} holds at every $a\in A$ for every $a\in W\in\sigma$.
\end{theorem}
\begin{proof}
Necessity follows by choosing $V=B_p(a,r)$ with $B_p(a,3r)\subseteq W$: the distance from $V$ to $X\setminus W$ in $d$ is at least $2r$.

For sufficiency the case $A=\varnothing$ is immediate. Otherwise fix $a\in A\cap W$. In a locally compact zero-dimensional metric space each point has a base of compact clopen neighborhoods: choose a relatively compact neighborhood inside the given one and then a clopen neighborhood inside it. Thus choose a compact clopen set $C$ in $A$ with $a\in C\subseteq A\cap W$. By normality of $(X,\sigma)$, choose an open $W_0$ such that
\[
 C\subseteq W_0\subseteq\cl_\sigma W_0\subseteq W\setminus(A\setminus C).
\]
For each $b\in C$, (SB) supplies an open $V_b\ni b$ with $\dist_d(V_b,X\setminus W_0)>0$ and $V_b\subseteq W_0$. Choose a finite subcover of $C$ and let $U$ be its union. Then $\Delta=\dist_d(U,X\setminus W_0)>0$, since it is the minimum of finitely many positive distances. Define
\[
 f(y)=\min\{\delta,\dist_d(y,U)\},\qquad 0<\delta\le\min\{1,\Delta\}.
\]
This is $d$-nonexpansive, identically zero near every point of $C$, and identically $\delta$ on the open neighborhood $X\setminus\cl_\sigma W_0$ of $A\setminus C$. Outside $A$ it is $\sigma$-continuous because $A$ is closed and the two subspace topologies agree there. Thus $f\in\Lip(d,\sigma)$, $f(a)=0$ and $f=\delta$ outside $W$. The complement of $A$ is open in both topologies, so subspace agreement there implies ambient agreement. Since $A$ is locally separable, Lemmas~\ref{lem:assembly} and~\ref{lem:partialpatch} give the required metric.
\end{proof}

For $A=S$, the subspace agreement holds by definition. Thus Theorem~\ref{th:single} completes the proof of Theorem~\ref{th:main}. For finite $A$ this recovers \cite[Corollary~4.3]{Infinite}. The present criterion also covers nonseparable locally compact zero-dimensional cores. In particular when the subspace agreement holds, it applies to any $A$ that is countable and compact in the original metric: its target subspace is compact and countable, hence zero-dimensional (at each point choose metric-ball radii avoiding the countably many distances). The compactness of the core is not needed globally, but local compactness cannot simply be dropped, as Section~\ref{sec:examples} shows.

\section{Chain closure and canonical geometry}\label{sec:chains}
We first give an open-chain formulation valid for arbitrary $T_1$ targets. The canonical compact-target procedure then eliminates the choice of chain relations altogether.
\subsection{Open-chain criterion}\label{subsec:r8}
Let $(X,d)$ be a metric space and let $\sigma\subseteq\tau_d$ be a $T_1$ topology. A \emph{dyadic open-chain system} for $(d,\sigma)$ is a sequence $(U_n)_{n\ge0}$ of symmetric open subsets of $(X\times X,\sigma\times\sigma)$ such that
\begin{equation}\label{r8:eq:relations}
 U_0=X\times X,\qquad
 \Delta_X\subseteq U_n,\qquad
 \bigl\{(x,y):d(x,y)<2^{-n}\bigr\}\subseteq U_n\quad(n\ge1).
\end{equation}
One may impose $U_{n+1}\subseteq U_n$ by replacing $U_n$ by $\bigcap_{j=0}^nU_j$. This preserves \eqref{r8:eq:relations} and can only increase the chain costs defined below, so it preserves the lower bound in \eqref{r8:eq:CS}. Given such a system, define for $x\ne y$
\begin{equation}\label{r8:eq:chains}
 L_U(x,y)=\inf\left\{\sum_{i=1}^k2^{-n_i}:
 \begin{array}{l}k\ge1,\ z_0=x,\ z_k=y,\\
 (z_{i-1},z_i)\in U_{n_i},\quad n_i\in\mathbb N_0\end{array}\right\},
 \qquad L_U(x,x)=0.
\end{equation}
The direct $U_0$ edge makes the infimum finite. The triangle inequality follows by concatenating chains, as in standard shortest-path metrization (cf.\ \cite{Frink,DMV}). We impose the \emph{chain-neighborhood separation} condition
\begin{equation}\label{r8:eq:CS}
\forall x\in W\in\sigma\quad\exists\varepsilon>0:\qquad
 \inf_{y\notin W}L_U(x,y)\ge\varepsilon,
\end{equation}
where the infimum of an empty set is $+\infty$. Equivalently, for each such $(x,W)$ there is an $n$ such that \emph{every} chain starting at $x$ and having total dyadic cost $<2^{-n}$ ends in $W$. The latter statement involves only $U_j$ and finite chains, not an unknown metric.

\begin{theorem}[Open-chain domination criterion]\label{r8:th:main}
Let $(X,d)$ be a metric space and $\sigma\subseteq\tau_d$ a $T_1$ topology. The following are equivalent.
\begin{enumerate}
\item[\textup{(i)}] There exists a metric $q\le d$ inducing $\sigma$.
\item[\textup{(ii)}] There exists a dyadic open-chain system $(U_n)_{n\ge0}$ satisfying \eqref{r8:eq:CS}.
\end{enumerate}
If \textup{(ii)} holds, then $p=\tfrac12L_U$ is such a metric. The statement holds without any countability or local-compactness assumption on $(X,\sigma)$.
\end{theorem}
\begin{proof}
Suppose (i) holds and let $q_0=\min\{q,1\}$. Set $U_0=X\times X$ and
\[
 U_n=\{(u,v):q(u,v)<2^{-n}\}\quad(n\ge1).
\]
These sets are symmetric and $\sigma\times\sigma$-open because $q$ is jointly continuous in its metric topology. The inequality $q\le d$ gives the last inclusion in \eqref{r8:eq:relations}. For any admissible edge at level $n\ge1$ we have $q_0(u,v)<2^{-n}$; for a level-zero edge we have $q_0(u,v)\le1$. By the triangle inequality along a chain,
\begin{equation}\label{r8:eq:lower}
 q_0(x,y)\le L_U(x,y).
\end{equation}
Given $x\in W\in\sigma$, choose $r>0$ with $B_{q_0}(x,r)\subseteq W$. Then $L_U(x,y)\ge r$ for $y\notin W$, proving \eqref{r8:eq:CS}. In fact $L_U\le2q_0$ for this system. If $q_0(x,y)\ge1/2$ use $U_0$. For $0<q_0(x,y)<1/2$, choose $n\ge1$ with $2^{-(n+1)}\le q_0(x,y)<2^{-n}$. Then $q(x,y)=q_0(x,y)$ and the level-$n$ edge costs at most $2q_0(x,y)$.

Conversely, suppose (ii) holds. The chain formula makes $L_U$ a symmetric pseudometric satisfying the triangle inequality. It also satisfies
\begin{equation}\label{r8:eq:upper}
 L_U(x,y)\le 2d(x,y).
\end{equation}
Indeed, if $d(x,y)\ge\tfrac12$, the level-zero edge gives $L_U(x,y)\le1\le2d(x,y)$. If $0<d(x,y)<\tfrac12$, choose $n\ge1$ so that $2^{-(n+1)}\le d(x,y)<2^{-n}$; the one-edge chain in $U_n$ has length $2^{-n}\le2d(x,y)$. The case $x=y$ is immediate.

We next show that every $L_U$-ball is $\sigma$-open. Fix $x\in X$, $r>0$, and $y$ with $L_U(x,y)<r$. If $y\ne x$, choose a chain from $x$ to $y$ with total cost $<r$. Keeping every vertex except the final one fixed, replace its last edge $(z,y)\in U_n$ by $(z,y')$ for $y'$ in the $\sigma$-open section $U_n[z]$. This gives $L_U(x,y')<r$ throughout an open neighborhood of $y$. If $y=x$, choose $n$ large enough that $2^{-n}<r$; the open section $U_n[x]$ is contained in the $L_U$-ball. Therefore
\begin{equation}\label{r8:eq:topinc}
 \tau_{L_U}\subseteq\sigma.
\end{equation}
Condition \eqref{r8:eq:CS} says that every $\sigma$-neighborhood $W$ of $x$ contains some $L_U$-ball centered at $x$. Hence $\sigma\subseteq\tau_{L_U}$. Finally, since $\sigma$ is $T_1$, for distinct $x,y$ there is $W\in\sigma$ containing $x$ but not $y$. Condition \eqref{r8:eq:CS} gives $L_U(x,y)>0$. Thus $L_U$ is a metric, its topology is $\sigma$, and $p=L_U/2$ satisfies $p\le d$ by \eqref{r8:eq:upper}.
\end{proof}

\begin{corollary}[Compact target: pairwise separation suffices]\label{r8:cor:compact}
If $(X,\sigma)$ is compact and Hausdorff, the chain-neighborhood condition \eqref{r8:eq:CS} in Theorem~\ref{r8:th:main} may be replaced by $L_U(x,y)>0$ for all $x\ne y$.
\end{corollary}
\begin{proof}
The proof of Theorem~\ref{r8:th:main} shows that all $L_U$-balls are $\sigma$-open, independently of \eqref{r8:eq:CS}. If $L_U$ separates points, the identity $(X,\sigma)\to(X,\tau_{L_U})$ is a continuous bijection from a compact space onto a Hausdorff space and hence is a homeomorphism. Necessity is immediate from \eqref{r8:eq:CS}.
\end{proof}

Combining Theorems~\ref{r8:th:main} and~\ref{th:locus}, a metrizable target admits \eqref{eq:target} exactly when $S\subseteq F$ and an open-chain system satisfying \eqref{r8:eq:CS} exists, without any local separability assumption. Unlike (SB), the chain condition controls paths of arbitrarily many links.

\subsection{Alternating lower semicontinuous and chain closure}\label{subsec:relax}
For a symmetric $b:X^2\to[0,1]$ vanishing on the diagonal, the operators $\LSC$ and $\Path$ in \eqref{eq:L}--\eqref{eq:P} are monotone in the pointwise order and satisfy $\LSC b\le b$ and $\Path b\le b$. The first is the greatest $\sigma\times\sigma$-lower semicontinuous function below $b$, and the second is the greatest pseudometric below $b$. For the former assertion, the strict superlevel sets of $\LSC b$ are open by its neighborhood definition; any lower semicontinuous minorant is bounded by these neighborhood suprema. For the latter, concatenate chains and use the triangle inequality for any competing pseudometric. Both operators preserve symmetry and vanishing on the diagonal. Their order matters, since the path pseudometric of a lower semicontinuous edge cost need not itself be lower semicontinuous, as Example~\ref{ex:two} will show.

\begin{proposition}[Countable stabilization]\label{prop:iteration}
If $\sigma$ is second-countable, the sequence \eqref{eq:iteration} stabilizes at an ordinal $\alpha<\omega_1$. Its value $r_*$ is the greatest $\sigma\times\sigma$-lower semicontinuous pseudometric dominated by $d\wedge1$. In particular, every $\sigma$-compatible metric $q\le d$ satisfies $q\wedge1\le r_*$.
\end{proposition}
\begin{proof}
Transfinite recursion gives a decreasing sequence of pseudometrics: at successor stages this follows from $\Path$, and at limit stages the triangle inequality passes to the pointwise infimum of a decreasing family (approximate both terms of the triangle inequality at a common later index). If $r$ is a lower semicontinuous pseudometric below $r_0$, induction gives $r\le r_\alpha$ for every $\alpha$, since both $\LSC$ and $\Path$ fix $r$.

Write $u_\alpha=\LSC r_\alpha$ and fix a countable base $\mathcal B$ of $X^2$ in $\sigma\times\sigma$. If $u_\alpha\ne u_{\alpha+1}$, choose a rational $t\in[0,1)$ and $B\in\mathcal B$ with
\[
 B\subseteq\{u_\alpha>t\},\qquad B\not\subseteq\{u_{\alpha+1}>t\}.
\]
Such a pair exists by strict inequality at some point and openness of the first superlevel set. The pair $(t,B)$ cannot occur at a later step because the superlevel sets decrease. Since the set of available pairs is countable, $u_\alpha=u_{\alpha+1}$ for some $\alpha<\omega_1$. Applying $\Path$ gives $r_{\alpha+1}=r_{\alpha+2}$. All subsequent values, including those at limits, are then equal. At a fixed point $r_*$,
\[
 r_*=\Path\LSC r_*\le\LSC r_*\le r_*.
\]
Thus $r_*$ is lower semicontinuous and the induction above proves maximality. The metric $q\wedge1$ is jointly continuous and lies below $r_0$, proving the last assertion.
\end{proof}

\begin{proof}[Proof of Theorem~\ref{th:canonical}]
By compact metrizability $X$ is second-countable, so Proposition~\ref{prop:iteration} gives $r_*$. Write $e$ for the right-hand side of \eqref{eq:envelope}. This supremum of continuous pseudometrics is a lower semicontinuous pseudometric bounded by $d\wedge1$. Maximality gives $e\le r_*$.

To prove the reverse inequality even when $r_*$ has zero-distance pairs, let $E=\{(x,y):r_*(x,y)=0\}$. This is a closed equivalence relation on the compact Hausdorff space $(X,\sigma)$. Let $\pi:X\to K=X/E$ be the topological quotient. It is compact Hausdorff by the closed-equivalence-relation theorem. The triangle inequality makes $\bar r([x],[y])=r_*(x,y)$ a well-defined bounded metric on $K$. Its closed sublevel sets in $K^2$ are the images under $\pi\times\pi$ of the corresponding closed sublevel sets of $r_*$; these images are compact and therefore closed. Hence $\bar r$ is lower semicontinuous on $K^2$.

The metric topology of $\bar r$ refines the quotient topology: given $k\in O$ open in $K$, if $K\setminus O\ne\varnothing$, the lower semicontinuous positive function $\bar r(k,\cdot)$ has a positive minimum on that compact set. A sufficiently small $\bar r$-ball is therefore contained in $O$. Consequently $(K,\bar r)$, with its compact quotient topology, is a compact topometric space. By Ben Yaacov's compact topometric metric-recovery theorem \cite[Definition~2.3 and Theorem~2.5(ii)]{BY}, $\bar r$ is the supremum of the differences of topologically continuous $\bar r$-nonexpansive real functions. Each such function attains its minimum on $K$ and has oscillation at most $1$ because $\bar r\le1$. Subtracting the minimum gives values in $[0,1]$ without changing differences. Pulling them back by $\pi$ gives members of $\Lip(d,\sigma)$ because $r_*\le d\wedge1$. Thus $e\ge r_*$ and \eqref{eq:envelope} follows.

If \eqref{eq:target} holds, Proposition~\ref{prop:iteration} shows that $r_*\ge p\wedge1$ and Theorem~\ref{th:locus} gives $S\subseteq F$. Conversely, if \eqref{eq:canonicaltest} holds, \eqref{eq:envelope} says that $\Lip(d,\sigma)$ separates points. Its initial topology is Hausdorff and coarser than compact Hausdorff $\sigma$, hence equals $\sigma$. The closed subspace $S$ is compact metrizable, so Corollary~\ref{cor:reflection} gives the desired metric. Only the test pseudometric $r_*$ is canonical. The proof of existence of a compatible metric uses auxiliary choices, and $F$ enters only through $S\subseteq F$.
\end{proof}

\begin{remark}[The terminal value need not itself induce the target topology]\label{rem:no_max}
Let $X=\{a\}\cup\{x_n:n\ge1\}$ with the discrete $0/1$ metric $d$, and give $X$ the convergent-sequence topology $\sigma$ with $x_n\to a$. The discrete metric is lower semicontinuous for every Hausdorff topology, so here $r_*=d$, although $\tau_d\ne\sigma$. For $N\ge1$, let $h_N(a)=0$, $h_N(x_n)=1$ for $n\le N$, and $h_N(x_n)=(n-N+1)^{-1}$ for $n>N$. Since $0\le h_N\le1$, it is $d$-nonexpansive. The same four bounds as in Lemma~\ref{lem:partialpatch} give metrics $p_N(x,y)=\min\{d(x,y),h_N(x)+h_N(y)\}\le d$ since $h_N$ vanishes only at $a$. Each $x_n$ is isolated for $p_N$, and $p_N(a,x_n)=h_N(x_n)\to0$. Thus $\tau_{p_N}=\sigma$. For each fixed distinct pair, $p_N(x,y)=d(x,y)$ for all sufficiently large $N$. A greatest dominated compatible metric would therefore have to equal $d$, a contradiction. Thus the canonical criterion determines feasibility, not a greatest compatible metric. This differs from the fixed-rate extremal problem in \cite{Infinite}.
\end{remark}

\section{Sharp examples}\label{sec:examples}
The first example shows that positive pointwise separation by continuous nonexpansive functions does not suffice on a noncompact target. The second shows that the single-buffer condition does not control long chains even when the target is compact, and that the canonical construction cannot in general stop after one relaxation-and-chain step.

\begin{example}[Point separation without neighborhood separation]\label{ex:pairs}
We revisit \cite[Example~4.4]{Infinite} to compute both envelopes. Let $X=\{0\}\cup\{u_n,v_n:n\ge1\}\subseteq\R$, where $u_n=n$, $v_n=n+1/(n+1)$, and let $d$ be Euclidean distance restricted to $X$. Give $X$ the topology $\sigma$ that is the topological sum of the convergent sequence $u_n\to0$ and the discrete set $\{v_n:n\ge1\}$. Then $\sigma$ is metrizable, strictly coarser than the discrete topology $\td$, and $S=D=\{0\}$. For $z\ne0$ take $f_z(t)=d(z,t)\wedge1$. It is $d$-nonexpansive and is continuous at the only nonisolated point since $f_z(0)=1=f_z(u_n)$ for all sufficiently large $n$. For any distinct pair one endpoint $z$ is nonzero, and $f_z$ realizes its truncated distance. Thus
\[
 e(x,y):=\sup_{f\in\Lip(d,\sigma)}|f(x)-f(y)|=(d\wedge1)(x,y).
\]
As a supremum of continuous pseudometrics, $e$ is lower semicontinuous. Hence $r_0$ is already fixed and $r_*=e$. Its metric topology is discrete. But for any $f\in\Lip(d,\sigma)$, continuity and $d(u_n,v_n)\to0$ imply $f(v_n)\to f(0)$, so $f$ cannot separate $0$ uniformly from the complement of the clopen neighborhood $W=\{0\}\cup\{u_n:n\ge1\}$. In fact any dominated compatible metric would satisfy $q(0,v_n)\le q(0,u_n)+d(u_n,v_n)\to0$, a contradiction. The obstruction is visible in the strict inequality
\[
 \sup_{f\in\Lip(d,\sigma)}\inf_{y\notin W}|f(0)-f(y)|
 =0<1=\inf_{y\notin W}\sup_{f\in\Lip(d,\sigma)}|f(0)-f(y)|.
\]
A different function can witness each pair, but one function cannot witness the whole complement.
\end{example}

\begin{example}[A two-stage collapse with positive single buffers]\label{ex:two}
There is a compact metrizable target with defect closure homeomorphic to $[0,1]$ for which (SB) holds everywhere and $r_1$ is a genuine metric, but $r_2$ collapses the entire defect closure to one point. In particular no dominated compatible metric exists. The same construction yields a countable, closed, zero-dimensional, nonlocally compact defect core with (SB) everywhere and no dominated compatible metric.

Let $C=[0,1]\times\{0\}\subseteq\R^2$. For each prime $p\ge3$, each $1\le i\le p-2$ and $k\ge1$, put $t_{p,i,k}=2^{-p}3^{-i}5^{-k}$ and
\[
 u_{p,i,k}=(i/p,t_{p,i,k}),\qquad
 v_{p,i,k}=((i+1)/p,t_{p,i,k}).
\]
Put $X=C\cup\{u_{p,i,k},v_{p,i,k}\}$, with the target topology $\sigma$ induced by the Euclidean subspace metric $m$. The positive heights are distinct for distinct triples. Only finitely many triples have height above any prescribed positive threshold. Therefore the off-axis points are isolated and all their accumulation points belong to $C$. Thus $X$ is compact. Define $d(x,x)=0$ and, for $x\ne y$,
\begin{equation}\label{eq:exd}
 d(x,y)=\begin{cases}
 p^{-2},&\{x,y\}=\{u_{p,i,k},v_{p,i,k}\}\text{ for some }(p,i,k),\\
 1,&\text{otherwise}.
 \end{cases}
\end{equation}
The designated pairs are disjoint, so a triangle of distinct vertices has at most one side shorter than $1$. Thus $d$ is a metric. Its topology is discrete and it is complete: a $d$-Cauchy sequence is eventually confined to a singleton or one designated pair and is then eventually constant. Exactly the points of $C$ have changed ambient neighborhood filters, since all its points are nonisolated in $\sigma$ and all off-axis points are isolated. Hence $D=S=C$.

The identity $(X,d)\to(X,m)$ is uniformly continuous. For $d(x,y)<1$ with $x\ne y$, we have $m(x,y)=1/p=\sqrt{d(x,y)}$ on the designated edges. For any $x\in W\in\sigma$, choose $r>0$ with $B_m(x,3r)\subseteq W$ and let $V=B_m(x,r)$. For $u\in V$ and $v\notin W$ we have $m(u,v)\ge2r$, hence $d(u,v)\ge\min\{1,4r^2\}$. Thus (SB) holds throughout $X$.

Write $z_{p,i}=(i/p,0)$ for $1\le i\le p-1$. We claim that all off-diagonal edges of $\LSC d$ with cost less than $1$ are exactly the designated off-axis pairs and the adjacent core pairs $\{z_{p,i},z_{p,i+1}\}$, and their costs are $p^{-2}$. To see this, if $(\LSC d)(x,y)<1$ for $x\ne y$, choose sequences $x_j\to_\sigma x$, $y_j\to_\sigma y$ whose $d$-distances tend to $(\LSC d)(x,y)$. Indeed, use the product of the $m$-balls of radius $1/j$ and approximate its infimum within $1/j$. The resulting infima increase to $(\LSC d)(x,y)$ by \eqref{eq:L}. Eventually the pairs are distinct and designated. If their prime indices were unbounded, a subsequence of those indices would tend to infinity. Along it $m(x_j,y_j)\to0$, forcing $x=y$. Passing to a subsequence, fix a prime $p$, an index $i$ and an orientation of the pair. If the third indices $k$ remain bounded along a subsequence, the limit is a designated off-axis pair; otherwise $k\to\infty$ and the limit is the adjacent core pair. Conversely the off-axis pairs are available directly, and the core pairs are limits of designated pairs. Distinct primes give disjoint rows of core points, since the nonintegral fractions $i/p$ are reduced. Hence the prime index associated with each of these limiting pairs is unique, which proves the claimed edge costs.

It follows that the graph of off-diagonal edges with $\LSC d$-cost less than $1$ has only finite components: designated off-axis pairs, the finite core rows, and singleton vertices. Within each finite nonsingleton component the positive edge costs are bounded below by the reciprocal square of its prime. A chain leaving a component must pay at least $1$. Consequently $r_1=\Path\LSC d$ is a genuine metric on $X$. In particular, for the distinct endpoints $a=(0,0)$ and $b=(1,0)$, both singleton vertices, $r_1(a,b)=1$.

However, for every prime $p\ge3$,
\[
 r_1(z_{p,1},z_{p,p-1})\le (p-2)p^{-2}\le 1/p.
\]
As $p$ tends to infinity through the primes, the two endpoints of these rows tend in $\sigma$ to $a$ and $b$. Thus $(\LSC r_1)(a,b)=0$ and $r_2(a,b)=0$. This rules out a dominated compatible metric by Proposition~\ref{prop:iteration}. In particular positivity of the first shortest-chain pseudometric alone is not a valid existence test, even on a compact target.

In fact $r_2=r_*$. For any $s,t\in C$ choose, in the same prime row, points $z_{p,i_p}\to s$ and $z_{p,j_p}\to t$. Their $r_1$-distance is at most $(p-2)p^{-2}$, so $\LSC r_1$ vanishes on $C^2$. If one endpoint is off the axis, it is isolated and its $r_1$-distance to every point other than itself and its partner is $1$. For a point on the axis one may choose a neighborhood missing both isolated partners. Pairs of isolated points are unchanged. Hence $\LSC r_1$ agrees with $d$ off $C^2$. This function is a pseudometric: after identifying $C$ to a point, the only distances below $1$ between distinct points are those of disjoint designated pairs. It is lower semicontinuous by construction, so $\Path$ leaves it unchanged and no subsequent step changes it.

Finally, replace $C$ by $C_{\Q}=(\Q\cap[0,1])\times\{0\}$ and keep every off-axis point, with the same two metrics restricted to the resulting subspace $X'$. Every point of $C_{\Q}$ is nonisolated in the target and isolated for $d$, whereas every off-axis point is isolated for both. Hence $D=S=C_{\Q}$ in $X'$. This set is closed in $X'$, countable and zero-dimensional by the ball-radius argument of Section~\ref{sec:geometry}. It is nowhere locally compact: every neighborhood in $C_{\Q}$ contains a rational sequence converging in the ambient interval to an irrational point, without any convergent subsequence in $C_{\Q}$. The same buffer estimate holds on $X'$. The argument computing $\LSC d$ applies directly in this subspace: all designated pairs and their row limits remain, and the same subsequence argument excludes any other cheap edges. The row estimates therefore still apply. Again $r_2(a,b)=0$ precludes a dominated compatible metric. This demonstrates that local compactness in Theorem~\ref{th:single} cannot be removed merely by assuming countability and zero-dimensionality.
\end{example}

\begin{example}[An uncountable nonseparable defect closure]\label{ex:nonsep}
Let $I$ be uncountable and discrete, $K$ the Cantor space, and $b$ an isolated point. Give $X=I\times(K\sqcup\{b\})$ the product topology $\sigma$ and take $d$ to be the discrete zero--one metric. Then $S=D=I\times K$ is locally compact, zero-dimensional, nonseparable and noncompact. Disjoint nonempty sets have $d$-distance $1$, so (SB) holds. Theorem~\ref{th:single} applies. Explicitly, use a Cantor metric of diameter $1$ within each copy of $K$ and assign distance $1$ to every other distinct pair. This metric induces $\sigma$ and is dominated by $d$. Every point $(i,b)$ outside $S$ is isolated.
\end{example}

\section{Concluding remarks}\label{sec:discussion}
The minimal exceptional set $S$ depends only on the two topologies, provided a dominated compatible metric exists. Lemma~\ref{lem:assembly} uses local separability to select countably many cutoffs on each clopen piece. Does (NB) on $S$ still suffice for existence without local separability?

For compact metrizable targets, Example~\ref{ex:two} distinguishes the first two stages of \eqref{eq:iteration}. The possible stabilization stages are related to Salo's alternating closures of relations \cite[Definition~1 and Lemma~2]{Salo}. For a symmetric zero--one cost vanishing on the diagonal, $\LSC$ closes its zero relation and $\Path$ takes its transitive closure. Our initial metric has only the diagonal as its zero relation, so positive costs must also be tracked.

On noncompact targets the two envelopes may agree and separate points even when no dominated compatible metric exists. Example~\ref{ex:pairs} isolates the missing point--complement separation.


\begin{thebibliography}{99}
\raggedright
\bibitem{BY} I.~Ben Yaacov, \emph{Lipschitz functions on topometric spaces}, J. Log. Anal. \textbf{5} (2013), no.~8, 1--21. \href{https://doi.org/10.4115/jla.2013.5.8}{doi:10.4115/jla.2013.5.8}.
\bibitem{DMV} O.~Dovgoshey, O.~Martio and M.~Vuorinen, \emph{Metrization of weighted graphs}, Ann. Comb. \textbf{17} (2013), 455--476. \href{https://doi.org/10.1007/s00026-013-0192-7}{doi:10.1007/s00026-013-0192-7}.
\bibitem{Frink} A.~H. Frink, \emph{Distance functions and the metrization problem}, Bull. Amer. Math. Soc. \textbf{43} (1937), 133--142. \href{https://doi.org/10.1090/S0002-9904-1937-06509-8}{doi:10.1090/S0002-9904-1937-06509-8}.
\bibitem{Hausdorff} F.~Hausdorff, \emph{Erweiterung einer Hom\"oomorphie}, Fund. Math. \textbf{16} (1930), 353--360. \href{https://doi.org/10.4064/fm-16-1-353-360}{doi:10.4064/fm-16-1-353-360}.
\bibitem{Ishiki} Y.~Ishiki, \emph{A factorization of metric spaces}, Colloq. Math. \textbf{174} (2023), 101--119. \href{https://doi.org/10.4064/cm9066-6-2023}{doi:10.4064/cm9066-6-2023}.
\bibitem{One} A.~Ja'afari Kalvan and E.~Shahoseini, \emph{One-point metrizable coarsenings: gauges and local metric preservation}, preprint (2026). \href{https://arxiv.org/abs/2609.13827v1}{arXiv:2609.13827v1}.
\bibitem{Finite} A.~Ja'afari Kalvan and E.~Shahoseini, \emph{Finite-point metrizable coarsenings: compatible gauges, simplicial metrics, and Hausdorff lower bounds}, preprint (2026). \href{https://arxiv.org/abs/2609.20514v1}{arXiv:2609.20514v1}.
\bibitem{Infinite} A.~Ja'afari Kalvan and E.~Shahoseini, \emph{Extremal metrics for coarsenings with countably many exceptional points}, preprint (2026). \href{https://arxiv.org/abs/2612.16810v1}{arXiv:2612.16810v1}.
\bibitem{Meg} M.~Megrelishvili, \emph{Lipschitz-free spaces: a topometric approach and group actions}, Mediterr. J. Math. \textbf{22} (2025), Article 202. \href{https://doi.org/10.1007/s00009-025-02967-3}{doi:10.1007/s00009-025-02967-3}.
\bibitem{Salo} V.~Salo, \emph{Entropy pair realization}, Ergodic Theory Dynam. Systems \textbf{43} (2023), 2471--2488. \href{https://doi.org/10.1017/etds.2021.175}{doi:10.1017/etds.2021.175}.
\end{thebibliography}
\end{document}